\documentclass[11pt,reqno]{amsart}
\usepackage{amssymb}
\usepackage{mathtools}
\usepackage[english]{babel}
\usepackage{epsfig}
\usepackage{mathptmx}
\usepackage{xcolor}
\usepackage{amsmath,amsfonts,amssymb}
\usepackage{mathtools}
\usepackage{mathrsfs}
\usepackage[all]{xy}
\usepackage{graphicx}
\usepackage{latexsym}
\usepackage{verbatim}
\numberwithin{equation}{section}

\newcommand{\R}{\mathbb R}

\newcommand{\C}{\mathbb C}

\def\id{{\sf id}}

\def\1#1{\overline{#1}}
\def\2#1{\widetilde{#1}}
\def\3#1{\widehat{#1}}
\def\4#1{\mathbb{#1}}
\def\5#1{\frak{#1}}
\def\6#1{{\mathcal{#1}}}
\def\C{\mathbb{C}}
\def\R{\mathbb{R}}

\def\id{\operatorname{id}}

\def\mb{\mathbb}
\newcommand{\Fa}{\operatorname{Fa}}

\newtheorem{theorem}{Theorem}[section]
\newtheorem{lemma}[theorem]{Lemma}
\newtheorem{proposition}[theorem]{Proposition}
\newtheorem{corollary}[theorem]{Corollary}

\theoremstyle{definition}
\newtheorem{definition}[theorem]{Definition}

\theoremstyle{remark}
\newtheorem{remark}[theorem]{Remark}

\numberwithin{equation}{section}

\title{Holomorphic retracts of Cartan domains of type IV}
\author[G. Ghosh]{Gargi Ghosh$^\ddagger$}
\address{G. Ghosh: Indian Institute of technology, Roorkee, 247667, India.} 
\email{gargi.ghosh@ma.iitr.ac.in}

\author[W. Zwonek]{W\l odzimierz Zwonek$^\dag$}
\address{W. Zwonek: Institute of Mathematics, Faculty of Mathematics and Computer Science, Jagiellonian University, \L ojasiewicza 6, 30-348 Krak\'ow, Poland} \email{wlodzimierz.zwonek@uj.edu.pl}


\thanks{$^\dag$ The research work is partially supported by the Sheng grant no.2023/48/Q/ST1/00048 of the National Science
Center, Poland. $^\ddagger$ The research work is supported by the project no.ANRF/ECRG/2024/003504/PMS and project no.ANRF/ARGM/2025/002558/MTR by ANRF, Government of India.}

\begin{document}
\begin{abstract} Let $L_n$ denote the Cartan domain of type IV or Lie ball of dimension $n.$ In this article, we explicitly describe all holomorphic retracts (up to an automorphism) of $L_n$ and determine the associated holomorphic retractions. Any holomorphic retract $L_n$ is biholomorphic either to the lower dimensional Lie ball $L_k$ for $1\leq k \leq n$ or to the open unit ball $\mb B_k$ (with respect to the Euclidean norm) in $\mb C^k$ for $1\leq k \le \frac{n}{2}.$
\end{abstract}

%\date{August 2024}

\maketitle

\section{Introduction}
Let $G$ be a domain in $\mb C^n.$ A holomorphic mapping $r:G\to G$ is called a {\it retraction} if $r\circ r=r$  and the range $D:=r(G)$ is called a {\it holomorphic retract} of $G$. A holomorphic retract $D$ is a complex manifold  \cite{Aba 1989}.  Given a domain $G\subseteq\mathbb C^n,$ a natural question is to determine all its holomorphic retracts and the corresponding holomorphic retractions. However, a holomorphic retract need not admit a unique holomorphic retraction. In this article, we determine all holomorphic retracts of the Cartan domain of type IV $L_n$ and corresponding holomorphic retractions.

The classification of the holomorphic retracts across various families of domains is motivated by their intrinsic geometric significance. For example, the one dimensional retracts of Lempert domains are complex geodesics; geometrically discs. Moreover, a domain may admit numerous complex geodesics that foliate it in different ways \cite{Lem 1981, Lem 1984, Bal-Mam 2024, Gho-Zwo 2025b}. On the other hand, the higher dimensional holomorphic retracts are considerably rarer, and domains with fewer symmetries tend to admit fewer holomorphic retracts. The holomorphic retracts in the unit Euclidean ball are intersections of affine subspaces with the ball itself or are images of lower dimensional balls centered at the origin under automorphisms -- in particular the $k$-dimensional retracts of the Euclidean ball are geometrically $k$-dimensional balls. In the case of the polydisc $\mathbb D^n$ the situation is similar -- these are graphs over a $\mathbb D^k$ (with $k$-coordinates chosen randomly). This was settled in \cite{Hea-Suf 1981}. Geometrically, holomorphic retracts of the polydisc $\mathbb D^n$ are $k$-dimensional polydiscs, $0\leq k\leq n$. Given a bounded domain $D\subset\mathbb C^n$ determine all (up to a biholomorphism) domains $G\subset\mathbb C^m$ such that the pair $(D,G)$ is a retract ($D$ is a $k$-dimensional retract of $G$). 
\begin{itemize}
    \item 
If $D\subset\mathbb C^n$ is a Lempert domain then the only one-dimensional retract of $D$ is the unit disc $\mathbb D$. 

\item The only $k$-dimensional holomorphic retract of the polydisc $\mathbb D^n$ is the polydisc $\mathbb D^k$.

\item The only $k$-dimensional holomorphic retract of the unit ball $\mathbb B_n$ is the unit ball $\mathbb B_k$.

\item The only two-dimensional holomorphic retract of the Lie ball $L_3$ is the bidisc (equivalently, $L_2$).

\item There are two holomorphically inequivalent two-dimensional holomorphic retracts in the tetrablock: the bidisc $\mathbb D^2$ and the symmetrized bidisc $\mathbb G_2$.
\end{itemize}

Recently, two dimensional holomorphic retracts were determined in the three dimensional Lie ball $L_3$ -- these are only the copies of $L_2$ or geometrically the bidiscs. Another domain where the two-dimensional holomorphic retracts were determined is the tetrablock.  In this case we have geometrically two domains: the bidisc and the symmetrized bidisc (see \cite{Gho-Zwo 2025b}). In the present paper we give a description of holomorphic retracts in Cartan domains of type IV (Lie balls) in arbitrary dimension providing next (after the polydisc and Euclidean ball) class of domains for which the problem is solved completely.

As we work within the class of Lempert domains and even more specifically bounded convex domains where the Lempert theorem on the equality of holomorphically invariant functions works well and the notion of complex geodesics is well-understood we refer in this context the reader to the monograph \cite{Jar-Pfl 2013}.

\section{Holomorphic retracts in Cartan domains}\subsection{Cartan domains and retracts} A bounded domain $D\subseteq \mb C^n$ is said to be symmetric if every point $p\in D$ is an isolated fixed point of an involutive automorphism of $D.$
E. Cartan completely classified the irreducible bounded symmetric domains in \cite{Car 1935} up to a biholomorphic isomorphism. Those domains are referred as irreducible {\it classical Cartan domains} in this article. We reproduce that list  below. In the list, we omit the term `irreducible' since there is no ambiguity

 \begin{itemize}
\item $\mathcal R_I(m\times n),\,m\leq n :$ The {\it classical Cartan domain of type $I$} consists of $m\times n$ complex matrices $A$ such that the spectral norm $||A||<1.$ The domain $\mathcal R_I(1\times n)$ is the unit ball of $\mb C^n$ with respect to the euclidean norm and we denote it by $\mb B_n$. 
\item $\mathcal R_{II}(n),\,5\leq n : $  The {\it classical Cartan domain of type $II$} consists of the $n \times n$ skew-symmetric matrices such that the spectral norm $||A||<1.$
\item $\mathcal R_{III}(n),\,2\leq n : $ The {\it classical Cartan domains of type $III$} is the set of $n \times n$ symmetric matrices such that the spectral norm $||A||<1.$
\item $\mathcal R_{IV}(n),\,5\leq n : $ The {\it classical Cartan domains of type $IV$} (alternatively, {\it the Lie ball} $L_n$) is the following domain :
\begin{equation}
L_n:=\left\{z\in\mathbb B_n: \sqrt{\left(\sum_{j=1}^n|z_j|^2\right)^2-\left|\sum_{j=1}^nz_j^2\right|^2}<1-\sum_{j=1}^n|z_j|^2\right\}.
 \end{equation}
\end{itemize} The above indexing is chosen to avoid repeatedly mentioning domains that are biholomorphically equivalent. For example, the following biholomorphic equivalences are well-known: $$\mathcal R_{III}(2) \cong L_3,\,\,\mathcal R_{I}(2\times 2) \cong L_4,\,\, \mathcal R_{II}(4) \cong L_6.$$ 
%We refer to the Cartesian products of above mentioned domains as {\it classical Cartan domains}.
Additionally, there are two more irreducible bounded symmetric domains of dimensions $16$ and $27.$ We refer to them as exceptional Cartan domain $E_V$ of type $V$ and $E_{VI}$ of type $VI$, respectively. %that we skip describing here in details. 
In the sequel, we collectively refer to above mentioned domains by  {\it irreducible Cartan domains}. These domains are bounded, balanced and convex. %There is some ambiguity in the numbering of types of classical domains in the literature. We follow the one presented above.

%Let denote $z\bullet z:=\sum_{j=1}^nz_j^2$ and $||z||:=\sqrt{\sum_{j=1}^n|z_j|^2}$ for  $z\in\mathbb C^n.$ A direct computation shows that $z\in L_n$ if and only if $||z||<1$ and $||z||^4-|z\bullet z|^2<(1-||z||^2)^2$ if and only if $||z||<1$ and $2||z||^2<1+|z\bullet z|^2.$

\begin{proposition}\label{proposition:rank}
Let $M$ be a holomorphic retract of a bounded symmetric domain $D$ of rank $r$. Then $M$ is biholomorphic to a Cartesian product of irreducible Cartan domains of the total rank at most $r$.
\end{proposition}
\begin{proof} Let $M$ be a holomorphic retract with a holomorphic retraction $r:D\to M$. Let us take $p\in M\subseteq D$. By definition, there exists an involutive automorphism $a$ of $D$ whose only fixed point is $p$. Then $a^{\prime}(p)=-{\rm id}_{T_pD}$. We note that the mapping $$b:=r\circ a|_M$$ is a holomorphic self-mapping of $M$ with the fixed point $p$. Now we show that $b$ has no other fixed point and $b\circ b={\rm id}_M.$ We prove it by contradiction. Suppose not, then for some $z\in M$ with $z\neq p,$ one has $b(z)=z$. Since $D$ is weakly totally geodesic, there exists a complex geodesic $\phi:\mb D \to D$ which passes through $z$ and $p.$ Additionally, since $a^{\prime}(p)=-{\rm id}_{T_pD},$ one may consider the complex geodesic $\phi$ to satisfy $a\circ\phi(-\lambda)=\phi(\lambda)$ for all $\lambda \in \mb D.$ Suppose that $z=\phi(-\lambda_0).$ Then $a(z)=a\circ\phi(-\lambda_0)=\phi(\lambda_0).$ Thus the three points $z,p,a(z)$ are lying in the complex geodesic $\phi.$ Moreover,  $r\circ \phi$ is a complex geodesic and the retraction $r$ fixes $z$ and $p.$ Since $a(z)\neq z,$ so $\lambda_0\neq-\lambda_0$ and therefore $r\circ \phi(\lambda_0) \neq  r\circ \phi(-\lambda_0),$ equivalently $ r\circ a(z)\neq r(z)$ which is a contradiction to our assumption. 

A standard calculation derives  $(b\circ b)^{\prime}(p)=(r^\prime(p))^2$ and thus $(b\circ b)^{\prime}(p)$ is the identity mapping on the tangent space $T_pM.$   Cartan's uniqueness theorem implies that $b\circ b$ is the identity mapping. Therefore, $M$ is a bounded symmetric domain.

%To show the inequality between the ranks we proceed as follows: 

%Let $\Omega$ be a Cartan domain and $M\subset \Omega$ be its holomorphic retract. 
 Since $D$ is convex, so a Lempert domain and being a holomorphic retract of it, $M$ is also Lempert, therefore for any $z,w\in M$ we have $$ c_D(\iota(z),\iota(w))=c_D(z,w)=l_D(z,w)=l_M(z,w)=c_M(z,w),$$ where $\iota : M \to D$ is the identity mapping and evidently the Lempert function $l_D(z,w)=l_M(z,w),$ also see \cite[Lemma 1]{HC2012}. This shows that $\iota$ is a Caratheodory distance $c_D$ preserving map.  By \cite[Theorem 1.1]{LemmensWalsh}, we get $\text{rank}(M)\leq \text{rank}(D).$ 
\end{proof} 
\begin{remark}\label{remark:rank}
    Proposition \ref{proposition:rank} and \cite[Theorem 1.1]{LemmensWalsh} also imply that if both $M$ and $D$ are irreducible Cartan domains and the genus of $D$ and $M$ are $r$ and $r^\prime$ respectively, then $$r^\prime p^\prime - \dim(M) \leq rp -\dim(D),$$ where rank$(M)=r^\prime.$ 
\end{remark}
We use Proposition \ref{proposition:rank} to determine the holomorphic retracts of the lower rank Cartan domains by comparing the ranks of Cartan domains. We start with the Cartan domains of type $I$, $\mb B_n$ whose rank is $1.$ 

\begin{corollary} Any $k$-dimensional holomorphic retract of the unit ball $\mb B_n$ is biholomorphic to $\mb B_k$ for $k\leq n$. 
\end{corollary} 

 \begin{proof}   Any holomorphic retract of the unit ball $\mb B_n$ is of the rank at most $1.$ From Proposition \ref{proposition:rank}, $\mb B_n$ cannot have any reducible domain as its retract. The only $k$-dimensional irreducible Cartan domain with rank $1$ is the unit ball $\mb B_k$ (or biholomorphic to it). Since the dimension of a retract of a domain cannot be bigger than the domain, the result follows. 
\end{proof} This result can be found in \cite[Chapter 8]{Rud 2008}. Any irreducible Cartan domain with rank $2$ is biholomorphic to exactly one of the following:
 \begin{center} \begin{tabular}{|c|c|}
     \hline Domains & $(d,p,k)$ \\ \hline \hline
      $L_n$ or $\mathcal R_{IV}(n)$ for $n\geq 5$ & $(n,n,n)$  \\\hline
      $\mathcal R_{I}(2\times n)$ for $n\geq 2$ & $(2n,n+2,4)$\\\hline
      %$\mathcal R_{II}(4)$ & $(6,6,6)$ \\\hline
       $\mathcal R_{II}(5)$ & $(10,8,6)$ \\\hline
      $\mathcal R_{III}(2)$ & $(3,3,3)$ \\ \hline
      $E_V$ & $(16,12,8)$ \\ \hline
 \end{tabular} \end{center}
     for $d$ and $p$ denoting the dimension and the genus of these domains with $k=rp -d$. Comparing the above table with Remark \ref{remark:rank}, one can immediately conclude that any $L_n,\,\,n\geq 5$ can never be a retract of $\mathcal R_{I}(2\times m)$ for $m\geq 2$ and $\mathcal R_{III}(2).$ Similarly, $\mathcal R_{I}(2\times m)$ for $m\geq 2$ cannot be a holomorphic retract of $\mathcal R_{III}(2).$
  
  Our primary objective is to classify all holomorphic retracts of the Lie balls $L_n$. Proposition \ref{proposition:rank} substantially narrows down the possibilities. Indeed, since every holomorphic retract of $L_n$ is a bounded symmetric domain of rank at most $2,$ the only possible retracts are those listed above, together with $\mb B_n$ and the product domains of the form $\mb B_m \times \mb B_k,$ where $m+k\leq n.$ However, $L_n$ being a bounded symmetric domain,  allows us to further restrict our attention to linear retracts. %Therefore, to identify the retracts of Lie balls, we need to restrict our search among the irreducible Cartan domains of rank at most $2$ which are the open unit balls $\mb B_n,$ the Lie balls $L_n$ and the exceptional Cartan domain of dimension $16.$
    
\subsection{Linear and holomorphic retracts}
%Our aim is to give a complete description of all holomorphic retracts in the Cartan domains of type IV.

%We look at the retracts in the following alternative (but equivalent) way. 
We start  with an alternative definition of a retract which will be used  interchangeably in the sequel. Let $k\leq n$ and $D$ and $G$ be two complex manifolds of dimension $k$ and $n,$ respectively. We say that $D$ is a {\it holomorphic retract} of $G$ if there are holomorphic mappings $i:D\to G$, $r:G\to D$ such that $r\circ i$ is the identity mapping $id_D$. 

\begin{definition}[Linear retracts] Let $D$ be a balanced domain in $\mathbb C^n$ and $V$ be a $k$-dimensional linear subspace of $\mathbb C^n.$ The intersection $V\cap D$ is said to be {\it a linear retract} of $D$ if there exists a retraction $R:D\to D\cap V$ which is a restriction of a linear mapping $R:\mb C^n \to V.$ We refer to the restriction map $R$ as a {\it linear retraction} of $D$. %JP Vigue 1986
\end{definition} We state a useful observation in the following remark that highlights the role of linear retractions in our setting. Although this result is known in the literature, we include it here for the sake of completeness. We start with the definition of the indicatrix. For $p\in D,$ the set $$I_D(p):=\{X\in\mathbb C^n:\kappa_D(p;X)<1\}$$ is called {\it the indicatrix} of $D$ at $z$ for the Kobayashi-Royden metric $\kappa_D$ \cite{Jar-Pfl 2013}. Let $F:D\to D$ be a holomorphic self-mapping. If $M=\rm Fix(F)$ is a complex manifold, for every $z\in D$
\begin{equation*}
F^{\prime}(z)(I_D(z))\subset I_D(z) \text{ and } F^{\prime}(z)|_{T_zM}=\id_{T_zM}.
\end{equation*}
%That is, we get some necessary condition for the structure of $\rm Fix(F)$. 
Additionally, if $F$ is a retraction, the mapping $F^{\prime}(z)$ maps $I_D(z)$ into $T_zM$.  Consequently, $I_D(z)\cap T_z M$ is a {\it linear retract}  of $I_D(z)$.

\begin{remark}\label{remark:linear-retracts}
  For a bounded symmetric domain $G,$ if $r:G\to D$ is a holomorphic retract, then $D$ is biholomorphic to a bounded symmetric domain. Without loss of generality, we may assume that $0\in D.$ Using the alternative definition of the retract, we start with the holomorphic mappings $i:D\to G$, $r:G\to D$ such that $r\circ i=\mathrm{id}_D.$ % with $i(0)=0$ and $r(0)=0$. 
  Since $G$ is a homogeneous domain, the automorphism group $\mathrm{Aut}(G)$ of $G$ acts transitively on $G.$ 
  We choose $\tau\in\mathrm{Aut}(G)$ with $\tau(i(0))=0$. Replacing $i$ by $\tau\circ i$ and $r$ by $r\circ\tau^{-1}$, without loss of generality, one can assume $i(0)=0$ and $r(0)=0$ with $r\circ i=\mathrm{id}_D$. Since the indicatrices of convex balanced domains satisfy the equalities $I_D(0)=D$, $I_G(0)=G$; the linear mappings $i^{\prime}(0):D\to G$ and $r^{\prime}(0):G\to D$ induce the retract $(D,G)$. A similar phenomena related to a linear retract can also be found in \cite[p. 14, Corollary 1.16]{Bal-Mam 2024} and \cite{Gho-Zwo 2025}. %And then keeping in mind that the indicatrices of convex balanced domains satisfy the equalities $I_D(0)=D$, $I_G(0)=G$, we may replace $i$ and $r$ with linear mappings $i^{\prime}(0)$ and $r^{\prime}(0)$ or reduce considerations to determining the linear retracts $D$ of $G$. %Recall that the indicatrix  is given as $I_D(p):=\{X\in\mathbb C^n:\kappa_D(p;X)<1\}$, where $\kappa_D$ denotes {\it the Kobayashi-Royden metric}. For facts on this notion see for instance \cite{Jar-Pfl 2013}.   
\end{remark}

\section{Main result}
%Perhaps first step should be limited to the Lie ball (Cartan domains of type IV) -- these Cartan domains have rank two and Proposition~\ref{proposition:rank} gives a necessary condition for a holomorphic retract. These could be only lower dimensional Lie balls (that are really holomorphic retracts), the balls (one may show that for instance $\mathbb B_k$ is a holomorphic retract in $L_n$, $n\geq 2k$). We should also consider other Cartan domains with rank two: the products of two Euclidean balls, very special Cartan domain of type $(I)$ -- matrices $2\times n$ and one special Cartan domain in dimension $16$. I guess that only first two cases are possible!!!??? 

%In this section, we show the following necessary form of holomorphic retracts of {\it Lie balls }. Let $\mathbb B_n$ denote the open unit ball in $\mb C^n$ with respect to the Euclidean norm, that is, $\mathbb B_n=\{z\in\mathbb C^n:||z||^2:=|z_1|^2+\ldots+|z_n|^2<1\}.$ The Cartan domain of type IV (or Lie balls) of dimension $n$ is defined by

In this section, we state the main results of this article. Our next theorem provides a complete characterization of the holomorphic retracts of Lie balls. In \cite[Theorem 2.3]{deF 1990}, Fabritiis proves that any totally geodesic complex submanifold of Lie balls with respect to the Bergman metric coincides with the image of following maps, up to an automorphism of $L_n.$  %Note that the Lie balls and Euclidean balls as in Theorem~\ref{theorem:lie-ball-retracts} are actually retracts. In fact, the mapping
\begin{enumerate}
    \item[\rm 1.] Let $1\leq k \leq n.$  The map $R_1:L_n \to L_k\times\{0\}$ is defined by \begin{equation*}
    R_1(z_1,\ldots,z_n)= (z_1,\ldots,z_k,0,\ldots,0).
\end{equation*}
\item[\rm 2.] Let $2\leq k \leq \frac{n}{2}.$ The map $R_2:L_n \to M_k$ is defined by \begin{equation*}
    R_2(z):= \left(\frac{z_1-iz_2}{2},\frac{z_2+iz_1}{2},\ldots, \frac{z_{2k-1}-iz_{2k}}{2},\frac{z_{2k}+iz_{2k-1}}{2},0,\ldots,0\right).
\end{equation*}
\end{enumerate}
We note that both $L_k\times\{0\}$ and $M_k$ are retracts of $L_n$ for the retractions $R_1$ and $R_2,$ respectively. In fact, $M_k$ is biholomorphic to the unit ball $\mb B_{k}.$ Our next result states that they are the only retractions of $L_n.$ 
%where $i(w):=\frac{1}{2}(w_1,iw_1,\ldots,w_k,iw_k,0,\ldots,0)$, $w\in\mathbb B_k$ is a holomorphic embedding of $\mathbb B_k$ into a retract of $L_n$.
\begin{theorem}\label{theorem:lie-ball-retracts}
Any non-trivial holomorphic retract $M$ of the Lie ball $L_n$ is biholomorphically equivalent to one of the following:
\begin{enumerate}
    \item the Lie ball $L_k$ for $1\leq k\leq n-1$.
    \item the unit ball for $\mathbb B_k$ $1\leq k\leq n/2$.
\end{enumerate}
\end{theorem}
In fact, we classify holomorphic retractions of the Lie ball. The following theorem is a refinement of Theorem \ref{theorem:lie-ball-retracts}. %In the sequel, we prove Theorem \ref{theorem:holomorphic-retracts-lie-ball}.

%\begin{remark}Remark that in the theorem above the third situation may occur only for $n>16$. Moreover, we think that actually the third case cannot hold; however, we are not able to prove it.\end{remark}

%Actually, the above listed mappings are the only retractions of $L_n$ being the Euclidean and Lie balls as is given in the theorem below.

\begin{theorem}\label{theorem:holomorphic-retracts-lie-ball}
    Any non-trivial holomorphic retracts of the Lie ball $L_n$ is one of the following images (up to an automorphism of $L_n$):
    \begin{itemize}
        \item[\rm 1.] The only one dimensional holomorphic retracts of $L_n$ are  complex geodesics obtained by 
        \begin{equation*}
          \mathbb D\owns \lambda\mapsto \left(\frac{\lambda+f(\lambda)}{2},\frac{i(\lambda-f(\lambda))}{2},0,\ldots,0\right)\in L_n,
          \end{equation*}
          for some holomorphic mapping $f:\mathbb D \to \mathbb D$ with $f(0)=0.$ A holomorphic retraction for such a complex geodesic  is given by $\phi_1: L_n \to L_n$ defined by $$\phi_1(z_1,z_2,\ldots,z_n)=\left(\frac{z_1-iz_2+f(z_1-iz_2)}{2},i\frac{z_1-iz_2-f(z_1-iz_2)}{2},0,\ldots,0\right).$$
\item[\rm 2.] For $2\leq k\leq n-1,$ the $k$-dimensional Lie balls are holomorphic retracts of $L_n$ obtained by $$L_k\owns (z_1\ldots,z_k)\mapsto(z_1\ldots,z_k,0,\ldots,0)\in L_n.$$ A corresponding holomorphic retraction $\phi_2:L_n \to L_n$ is given by  $$\phi_2(z_1,\ldots,z_k) = (z_1,\ldots,z_k,0,\ldots,0).$$
\item[\rm 3.]  For $2\leq k\leq n/2,$ the $k$-dimensional Euclidean balls are holomorphic retracts of $L_n$ obtained by $$\mathbb B_k\owns (z_1\ldots,z_n)\mapsto \frac{1}{2}(z_1,iz_1,\ldots,z_k,iz_k,0,\ldots,0)\in L_n.$$ A corresponding holomorphic retraction $\phi_3:L_n \to L_n$ is given by  $$\phi_3(z_1,\ldots,z_n) = \left(\frac{z_1-iz_2}{2},\frac{z_2+iz_1}{2},\ldots,\frac{z_{2k-1}-iz_{2k}}{2},\frac{z_{2k}+iz_{2k-1}}{2},0,\ldots,0\right).$$
\end{itemize}
\end{theorem}

\begin{remark} The complete description of complex geodesics in $L_n$ was first given in \cite{Aba 1994}.\end{remark} Proposition \ref{proposition:rank} enables us to restrict ourselves to a limited number of Cartan domains to prove the above theorem. We proceed case by case. Our first step excludes the possibility of the exceptional Cartan domain $E_V$ to be a retract of $L_n.$

\begin{theorem}
The exceptional Cartan domain $E_V$ of type $V$ is not a holomorphic
retract of the Lie ball $L_n$ for any $n$.
\end{theorem}

\begin{proof}
We prove it by contradiction. We fix $n.$ Suppose $E_V$ is a holomorphic retract of $L_n$. Then by Remark~\ref{remark:linear-retracts} we may assume that  there are
linear maps $i: E_V\to L_n$ and $r: L_n\to E_V$ with $r\circ i=\mathrm{id}_{E_V}$.
 This ensures that the injective linear transformation $i$ takes the boundary of $E_V$ to the boundary of $L_n.$ Even
 more, non-empty open part of the complex $5$-dimensional complex affine space from $\partial E_V$ (see \cite{Loo 1977}, also \cite[Section 4.5.5]{Viv 2014}) is mapped linearly and injectively to the boundary of $L_n$. But the latter contains open parts of at most one dimensional affine spaces \cite{Loo 1977}, \cite[Section 4.5.4]{Viv 2014}
 which is a contradiction. \end{proof}

Before we go to the rest of the proof, we present a useful result on the Shilov boundary under surjective mappings.

\subsection{A general result on the Shilov boundary under surjective mappings}
For a bounded domain $D\subset\mathbb C^n$ we denote $A(D):=\mathcal O(D)\cap\mathcal C(\overline{D})$. The point $a\in\partial D$ is called a {\it peak point for $A(D)$} if there is an $f\in A(D)$ such that $|f(a)|>|f(x)|$, $x\in\overline{D}\setminus\{a\}$. For bounded domains $D\subset\mathbb C^n$, $G\subset\mathbb C^k$ we denote by $A(D,G)$ functions from $\mathcal O(D,G)$ that extend continuously to $\overline{D}$. For $F\in A(D,G)$ we have then $F(\overline{D})\subset\overline{G}$. By $\partial_sD$ we denote {\it the Shilov boundary} of the bounded domain $D\subset\mathbb C^n$. Recall that
\begin{equation} \partial_s L_n=\{\omega x:|\omega|=1, x\in\mathbb R^n, x_1^2+\ldots+x_n^2=1\}\subset\partial\mathbb B_n\subset\mathbb C^n.
\end{equation}

Below we show a result that may be seen as closely related to Theorem 3.1 and Corollary 3.2 in \cite{Kos-Zwo 2013}.

\begin{theorem}\label{theorem:surjective-Shilov} Let $D\subset\mathbb C^n$, $G\subset\mathbb C^k$ be bounded domains and let $F\in A(D,G)$. Assume that $b\in F(\overline{D})$ is a peak point for $A(G)$. Then $F^{-1}(b)\cap\partial_s D\neq \emptyset$. 

Consequently, if $\partial_sG\subset F(\overline{D})$ then for any $b\in\partial_s G$ we have $F^{-1}(b)\cap \partial_sD\neq\emptyset$ and then $F(\partial_sD)\supset \partial_sG$.

\end{theorem}

\begin{proof} 
  Suppose that for some $b\in\partial G\cap F(\overline{D})$ that is a peak point for $A(G)$ we have $F^{-1}(b)\cap\partial_sD=\emptyset$. Then there is an $a\in\overline{D}\setminus\partial_sD$ such that $F(a)=b$ and $F(x)\neq b$ for any $x\in\partial_sD$. As $b$ is a peak point for $A(G)$ there is an $f\in A(G)$ with $|f(b)|>|f(y)|$, $y\in\overline{G}\setminus\{b\}$. But then $|f\circ F(a)|>|f\circ F(x)|$, $x\in\partial_sD$ -- a contradiction.

The second statement follows then from the fact that the Shilov boundary of a bounded domain $G$ is the closure of peak points for $A(G)$ \cite{Gam 1984}.
\end{proof}

\section{Proofs}

\subsection{Geometry of holomorphic retracts in the Lie ball -- proof of Theorem~\ref{theorem:lie-ball-retracts} - part (I)}

We present below the proof of the necessary form of holomorphic retracts of arbitrary Lie ball that are either the Euclidean or Lie balls.

\begin{proof} By Remark~\ref{remark:linear-retracts} we reduce the determination of holomorphic retracts in Cartan domains to that of linear retracts.

Consequently, the mappings $i,r$ in the definition of the retract may be assumed to be linear -- in particular, $r(\overline D)=\overline{G}$ or $\partial_sG\subset r(\overline{D})$.

%We list below all the possibilities of holomorphic retracts that are admissible by Proposition~\ref{proposition:rank} and exclude all the possibilities except for: Lie balls $L_k$, $1\leq k\leq n$, balls $\mathbb B_k$, $2\leq k\leq n/2$.

Recall that all the Cartan domains of rank at most two are biholomorphic to: Euclidean balls, Cartan domains of type (I) (being rectangular $2\times q$ matrices, $2\leq q$), Cartesian products of two Euclidean balls (with at least one of dimension at least two), Lie balls, Cartan domain of skew matrices $\mathcal R_{II}(5)$, exceptional Cartan domain of dimension $16$ (Cartan domain of type (V) denoted by $\mathcal R_{V}(16)$). 

At first we show that the Euclidean ball $\mathbb B_k$ may be a retract of $L_n$ only for $k\leq n/2.$

%First we need to exclude the situation of Cartesian products of two Euclidean balls (out of which at least one has dimension at least two), the Cartan domains of type (I) ($2\times q$ matrices, $2\leq q$) and the special Cartan domain of dimension $16$.

%............................................

%............................................

%............................................

Assume that the unit ball $\mathbb B_k$ is biholomorphic to a retract of $L_n$. Let $i:\mathbb B_k\to L_n$, $r:L_n\to\mathbb B_k$ be corresponding linear mappings such that $r\circ i$ is the identity.

By Theorem~\ref{theorem:surjective-Shilov} we get that
\begin{equation}
    r(\partial_S L_n)\supset\partial_s \mathbb B_k=\partial \mathbb B_k.
\end{equation}
%Actually, suppose that for some $z_0\in\partial_s\mathbb B_k\setminus r(\partial_s L_n)$. There is $F\in A(\mathbb B_k)$ such that $|F(z)|<|F(z_0)|$, $z\in\overline{\mathbb B_k}\setminus\{z_0\}$. 
%Note also that there is $w_0\in \partial L_n$ such that $r(w_0)=z_0$.

%Then the function $F\circ r\in A(L_n)$ and $|F(r(w))|<|F(r(w_0))|$ for all $w\in\partial_s L_n$, $w\neq w_0$ -- a contradiction.

Recall that $\partial_s L_n=\{\omega x:|\omega|=1, x\in\mathbb R^n, x_1^2+\ldots+x_n^2=1\}\subset\partial\mathbb B_n\subset\mathbb C^n$ so the real dimension of $r(\partial_s L_n)$ is at most $n$ whereas that of $\partial_s\mathbb B_k$ is equal to $2k-1$. Consequently, $k\leq\frac{n+1}{2}$. 

To finish the claim on the dimension of unit balls being holomorphic retracts it is sufficient to prove that the ball $\mathbb B_k$ is not a linear retract of $L_{2k-1}$. 

We shall then proceed inductively. Note that we already know (see \cite{Gho-Zwo 2025b}) that this is the case for $k=2$.  Suppose then that for some $k\geq 2$ the ball $\mathbb B_{k+1}$ is a linear retract of $L_{2k+1}$ and for all $2\leq l\leq k$ the ball $\mathbb B_l$ is not a retract of $L_{2l-1}$. Let $i:\mathbb B_{k+1}\to L_{2k+1}$ $r:L_{2k+1}\to\mathbb B_{k+1}$ be linear mappings with $r\circ i=\operatorname{id}$. Choose a vector $v\in\partial L_{2k+1}$, $v\perp i(\mathbb B_{k+1})$. Let $P$ be a bidisc in $L_{2k+1}$ existing from the polydisc theorem, $v\in \overline{P}$. The dimension of $P\cap i(\mathbb B_{k+1})$ is either $0$ or $1$.
Then there is a linear automorphism $A$ of $L_{2k+1}$ (preserving the orthogonality) such that $A(P)=L_2\times\{0\}^{2k-1}$. Then the dimension of $V:=A(i(\mathbb B_{k+1}))\cap (\{0\}^2\times L_{2k-1})$ is $k$ or $k+1$. In the latter case $V=A(i(\mathbb B_{k+1}))\subset \{0\}^2\times L_{2k-1}$ and then the maps $r\circ A^{-1}$ and $A\circ i$ would deliver a retraction of $\mathbb B_{k+1}$ in $L_{2k-1}$ -- a contradiction. Consider now the case when the dimension of $V$ is $k$. Then $i^{-1}(A^{-1}(V))\subset \mathbb B_{k+1}$ is a $k$-dimensional ball $B$. Now let $A\circ i$ be the suitable embedding of $V$ to $\{0\}^2\times L_{2k-1}$ with the retraction map being $r\circ A^{-1}$ composed with the orthogonal projection of $\mathbb B_{k+1}$ onto $B$ gives that $\mathbb B_k$ is a retract of $L_{2k-1}$ which contradicts the inductive assumption, too. We pause the further proof and move to the proof of Theorem~\ref{theorem:holomorphic-retracts-lie-ball}. \qed
\end{proof}

\subsection{Proof of Theorem~\ref{theorem:holomorphic-retracts-lie-ball} -- Lie balls and Euclidean balls as retracts} 
The expression for the Lie ball can be rewritten as \begin{equation*} 
    L_n:=\{z\in \mathbb B_n:2||z||^2<1+|z\cdot z|^2\},
\end{equation*}
where $||z||^2:=|z_1|^2+\ldots+|z_n|^2$ for $z\in \mb C^n$ and the symmetric bilinear form is denoted by \begin{eqnarray}\label{symbil}
    w\cdot z:=w_1z_1+\ldots w_nz_n,\,\,z,w\in\mathbb C^n.
\end{eqnarray} $L_1$ is the unit disc $\mathbb D.$ The domain $L_2$ is linearly equivalent to the bidisc $\mathbb D^2$ and the biholomorphism is given by $\phi:L_2 \to \mb D^2$ for
\begin{equation*}
     \phi(z_1,z_2)=(z_1+i z_2,-z_1+iz_2).
\end{equation*}  

\begin{proof} The one-dimensional case is covered by \cite{Aba 1994}. We consider now the candidates for holomorphic retracts: Euclidean balls $\mathbb B_k$, $2\leq k\leq\frac{n}{2}$ and lower-dimensional Lie balls $L_k$, $2\leq k\leq n-1$. 

Consider first the case of the unit ball. Recall that the description of the Lie ball $L_n$ may also be given by the complex norm
\begin{equation*}
    h^2(z):=||z||^2+\sqrt{||z||^4-|z\cdot z|^2}=:||z||^2+h_1^2(z),\; z\in\mathbb C^n.
\end{equation*}
If the linear retract is a ball $\mathbb B_k$ with $k\geq 2$ then consider the corresponding embedding $i:\mathbb B_k\to L_n$. Let $u,v\in\mathbb C^n$ be such that $u\perp v$, $||u||=||v||=1$, $u,v\in i(\mathbb C_k)$. In other words the function
\begin{equation*}
  g:  \mathbb C^2\owns(\lambda,\mu)\to h(\lambda u+\mu v)
\end{equation*}
is a norm satisfying the parallellogram law. In particular, that would imply that
\begin{equation*}
    2(g_1^2(\lambda,0)+g_1^2(0,\mu))=g_1^2(\lambda,\mu)+g_1^2(\lambda,-\mu),\;\lambda,\mu\in\mathbb C,
\end{equation*}
where $g_1(\lambda,\mu):=h_1(\lambda u+\mu v)$, $\lambda,\mu\in\mathbb C$.

Note that $g_1^2(\lambda,0)=|\lambda|^2\sqrt{||u||^4-|u\cdot u|^2}$, $g_1^2(0,\mu)=|\mu|^2\sqrt{||v||^4-|v\cdot v|^2}$.

Consequently, 
\begin{multline}\label{multline:paralellogram}
    2\left(|\lambda|^2\sqrt{1-|u\cdot u|^2}+|\mu|^2\sqrt{1-|v\cdot v|^2}\right)=2\left(|\lambda|^2\sqrt{||u||^4-|u\cdot u|^2}+|\mu|^2\sqrt{||v||^4-|v\cdot v|^2}\right)=\\
    \sqrt{||\lambda u+\mu v||^4-|\lambda^2 u\cdot u+\mu^2 v\cdot v+2\lambda\mu u\cdot v|^2}+\sqrt{||\lambda u-\mu v||^4-|\lambda^2 u\cdot u+\mu^2 v\cdot v-2\lambda\mu u\cdot v|^2}=\\
    \sqrt{(|\lambda|^2+|\mu|^2)^2-|\lambda^2 u\cdot u+\mu^2 v\cdot v+2\lambda\mu u\cdot v|^2}+\sqrt{(|\lambda|^2+|\mu|^2)^2-|\lambda^2 u\cdot u+\mu^2 v\cdot v-2\lambda\mu u\cdot v|^2}.
\end{multline}

First we claim that the following equalities must hold:
\begin{equation}\label{equation:necessary-condition}
u\cdot u=v\cdot v=u\cdot v=0.
\end{equation}
To see the property (\ref{equation:necessary-condition}) note that after squaring the equality (\ref{multline:paralellogram}) we get
\begin{multline*}
4\left(|\lambda|^4(1-|u\cdot u|^2)+|\mu|^4(1-|v\cdot v|^2)+2|\lambda|^2|\mu|^2\sqrt{(1-|u\cdot u|^2)(1-|v\cdot v|^2})\right)=\\
2(|\lambda|^2+|\mu|^2)^2-2|\lambda^2 u\cdot u+\mu^2 v\cdot v|^2-8|\lambda|^2|\mu|^2|u\cdot v|^2+
2\sqrt{P(\lambda,\mu)},
\end{multline*}
where
\begin{multline*}
    P(\lambda,\mu):=(|\lambda|^2+|\mu|^2)^4-2(|\lambda|^2+|\mu|^2)^2(|\lambda^2 u\cdot u+\mu^2 v\cdot v|^2+4|\lambda|^2|\mu|^2|u\cdot v|^2)+\\
    \left|\lambda^4 (u\cdot u)^2+\mu^4 (v\cdot v)^2+2\lambda^2\mu^2(u\cdot u v\cdot v-2(u\cdot v)^2)\right|^2
\end{multline*} is a polynomial of variables $\lambda,\overline{\lambda},\mu,\overline{\mu}$.

Transforming it we get further
\begin{multline*}
    |\lambda|^4(1-|u\cdot u|^2)+|\mu|^4(1-|v\cdot v|^2)+2|\lambda|^2|\mu|^2\left(2\sqrt{(1-|u\cdot u|^2)(1-|v\cdot v|^2)}-1+2|u\cdot v|^2\right)+\\ \lambda^2\overline{\mu}^2 u\cdot u \overline{v\cdot v}+\overline{\lambda}^2\mu^2\overline{u\cdot u} v\cdot v=
    \sqrt{P(\lambda,\mu)}
\end{multline*}
Squaring the last equality once more we get equality between two polynomials. 

%Then comparing the coefficients at $\lambda^4\overline{\mu}^4$ we get $u\cdot u\overline{v\cdot v}=0$ which gives $u\cdot u=0$ or $v\cdot v=0$. 

Comparing the coefficients at $|\lambda|^4\lambda^2\overline{\mu}^2$ we get the equality
\begin{equation*}
    2(1-|u\cdot u|^2) u\cdot u\overline{v\cdot v}=-2 u\cdot u \overline{v\cdot v}+2(u\cdot u)^2(\overline{u\cdot u} \overline{v\cdot v}-2\overline{u\cdot v}^2)
\end{equation*}
or equivalently
\begin{equation*}
    u\cdot u(\overline{v\cdot v}(1-|u\cdot u|^2)+u\cdot u \overline{u\cdot v}^2)=0.
\end{equation*}
Similarly by comparing the coefficients at $|\mu|^4\mu^2\overline{\lambda}^2$
we get
\begin{equation*}
    v\cdot v(\overline{u\cdot u}(1-|v\cdot v|^2)+v\cdot v \overline{u\cdot v}^2)=0. 
\end{equation*}
Compare also the coefficients at $|\lambda|^6|\mu|^2$ and $|\lambda|^2|\mu|^6$. We get then the equalities
\begin{equation*}
    4(1-|u\cdot u|^2)\left(2\sqrt{(1-|u\cdot u|^2)(1-|v\cdot v|^2)}-1+2|u\cdot v|^2\right)=4-8|u\cdot v|^2-4|u\cdot u|^2
\end{equation*}
and
\begin{equation*}
    4(1-|v\cdot v|^2)\left(2\sqrt{(1-|u\cdot u|^2)(1-|v\cdot v|^2)}-1+2|u\cdot v|^2\right)=4-8|u\cdot v|^2-4|v\cdot v|^2.
\end{equation*}

First we easily see that if $u\cdot u=0$ then $v\cdot v=0$ or $u\cdot v=0$. And analoguously if $v\cdot v=0$ then $u\cdot u=0$ or $u\cdot v=0$. In other words two out of three numbers $u\cdot u$, $v\cdot v$ and $u\cdot v$ vanish. 

Suppose that $u\cdot u,v\cdot v\neq 0$. Then 
\begin{equation*}
    \overline{v\cdot v}(1-|u\cdot u|^2)+u\cdot u\overline{u\cdot v}^2=\overline{u\cdot u}(1-|v\cdot v|^2)+v\cdot v\overline{u\cdot v}^2=0.
\end{equation*}
Consequently,
\begin{equation}\label{equation:formula-uv}
    |u\cdot u|^2(1-|v\cdot v|^2)=|v\cdot v|^2(1-|u\cdot u|^2)=-u\cdot u v\cdot v\overline{u\cdot v}^2.
\end{equation}
We easily get that $|u\cdot u|=|v\cdot v|=:x\in (0,1]$. Let $u\cdot u=\tau_u x$, $v\cdot v=\tau_v x$. We have then $\overline{u\cdot v}^2=-\overline{\tau_u}\overline{\tau_v}(1-x^2)$.

By utilizing the coefficients at $|\lambda|^6|\mu|^2$ and $|\lambda|^2|\mu|^6$ we get that $x=1$. The formula (\ref{equation:formula-uv}) gives that $u\cdot v=0$. By taking non-zero $\lambda,\mu\in\mathbb C$ such that $\lambda^2 u\cdot u+\mu^2 v\cdot v=0$ we arrive at a contradiction in (\ref{multline:paralellogram}).

%We need to check that the third number vanishes, too. But to see that it is sufficient to take into considerations the comparison of coefficients at $|\lambda|^6|\mu|^2$ and $|\lambda|^2|\mu|^6$. Actually, we get the equalities
%\begin{equation}
 %   4(1-|u\cdot u|^2)\left(2\sqrt{(1-|u\cdot u|^2)(1-|v\cdot v|^2)}-1+2|u\cdot v|^2\right)=4-8|u\cdot v|^2-4|u\cdot u|^2
%\end{equation}
%and
%\begin{equation}
%    4(1-|v\cdot v|^2)\left(2\sqrt{(1-|u\cdot u|^2)(1-|v\cdot v|^2)}-1+2|u\cdot v|^2\right)=4-8|u\cdot v|^2-4|v\cdot v|^2.
%\end{equation}

%...................................
%{\bf This part is not needed anymore}
%Comparing the coefficients at $|\lambda|^2|\mu|^2\lambda^2\overline{\mu}^2$ we get
%\begin{equation}
 %   4(2\sqrt{(1-|u\cdot u|^2)(1-|v\cdot v|^2)}-1+2|u\cdot v|^2)u\cdot u\overline{v\cdot v}=-4 u\cdot u \overline{v\cdot v},
%\end{equation}
%which by earlier considerations gives the equality $u\cdot v=0$, and finishes the proof of (\ref{equation:necessary-condition}.
%........................................................

Now we may complete the proof that $i(\mathbb B_k)$ is, up to an automorphism of $L_n$ the set $$\left \{\frac{1}{2}(z_1,iz_1,\ldots,z_k,iz_k,0,\ldots,0):z\in\mathbb B_k\right\}.$$ Actually, choose the orthonormal basis $V_1,\ldots,V_k$ of $i(\mathbb B_k)$. Using (real) orthonormal transformations we may assume that $V_j\in\mathbb C^{2j}\times\{0\}^{n-2j}$, $j=1,\ldots, k$. As $V_1\cdot V_1=0$ we conclude that $V_1=(z_1,iz_1,0,\ldots,0)$. Keeping in mind that $V_j \cdot V_l=0$, $j,l=1,\ldots,k$ we easily may assume that (changing the vectors if necessary) the space $i(\mathbb B_k)$ is as claimed.

Consider now the holomorphic retract $M$ whose geometric representation is $\mathbb B_k$. Applying the automorphism of $L_n$ we may assume that $0\in M$ and $T_0M$ is $i(\mathbb C_k)$.

Let now $R:L_n\to i(\mathbb B_k)$ be a retraction defined by the formula 
\begin{equation*} 
R(z):=\left(\frac{z_1-iz_2}{2},\frac{z_2+iz_1}{2},\ldots,\frac{z_{2k-1}-iz_{2k}}{2},\frac{z_{2k}+iz_{2k-1}}{2},0\ldots,0\right)
\end{equation*}
It follows from Theorem 1.10 in \cite{Gho-Zwo 2025b} that $R$ when restricted to $M$ is a biholomorphism to $i(\mathbb B_k)$. Denote by $S:=R^{-1}$. Then $S_{2j-1}(w)-iS_{2j}(w)=2w_{2j-1}$, $S_{2j}(w)+iS_{2j-1}(w)=2w_{2j}=2iw_{2j-1}$, $w\in i(\mathbb B_k)$, $1\leq j\leq k$. We first show that 
\begin{equation*}
    S_j(w)=w_j,\; j=1,\ldots,2k,\; w\in i(\mathbb B_k).
    \end{equation*}
    Actually, first note that $S_{2j}(i(z)))=-i(S_{2j-1}(i(z))-z_j)$, $j=1,\ldots,k$. As $S(i(z))$ belongs to $L_n$ we get for all $z\in\mathbb B_k$
\begin{eqnarray*}
&&4\left(\sum_{j=1}^k\left(|S_{2j-1}(i(z))-z_j/2|^2+|z_j/2|^2\right) \right)\\&=&2\left(\sum_{j=1}^k\left(|S_{2j-1}(i(z))|^2+|S_{2j-1}(i(z))-z_j|^2\right)\right)\\&<&
1+\left|\sum_{j=1}^k(S_{2j-1}^2(i(z))-(S_{2j-1}(i(z))-z_j)^2)\right|^2 \\ &=& 1+\left|\sum_{j=1}^k(2S_{2j-1}(i(z))-z_j)z_j\right|^2.
\end{eqnarray*}
Our aim is to show that $2S_{2j-1}(i(z))=z_j$, $j=1,\ldots,k$.

This will be the case if we show the following. Let $f:\mathbb B_k\to \mathbb C^k$ be holomorphic with
\begin{equation*}
   \sum_{j=1}^k(|f_j(z)-z_j|^2+|z_j|^2)<1+\left|\sum_{j=1}^k((f_j(z)-z_j)z_j)\right|^2,\;z\in\mathbb B_k
\end{equation*} then $f$ is the identity. This can be seen as follows. Passing to radial limits we get the weak inequality for almost all $z\in\partial\mathbb B^k$
\begin{equation*}
    \sum_{j=1}^k(|f_j^*(z)-z_j|^2+|z_j|^2)\leq 1+\left|\sum_{j=1}^k((f_j^*(z)-z_j)z_j)\right|^2.
    \end{equation*}
    The right hand side above is by the Schwarz inequality not bigger than $1+||f^*(z)-z||^2||z||^2$ with the equality iff $f^*(z)-z=\gamma(z) \overline{z}$, where $\gamma(z)\in\mathbb C$. 

Then it is to make use of the lemma below to conclude that $f(z)-z=0$ for all $z\in\mathbb B_k$.

\begin{lemma}
    Let $g:\mathbb B_n\to\mathbb C^n$, $n\geq 2$, be a bounded holomorphic mapping such that the radial limit $g^*(z)\in \mathbb C\, \overline{z}\,$  for almost all $z\in\partial\mathbb B_n$. Then $g\equiv 0$ on $\mathbb B_n$.
\end{lemma}
\begin{proof}
We know that $g^{*}(z)=\gamma(z)\overline{z}$, $||z||=1$, where $\gamma:\partial\mathbb B_n\to\mathbb C$ is a measureable bounded function. We need to show that $\gamma$ equals $0$ ae. Define $h_j(z):=g_j(z)z_j$, $j=1,\ldots,n$; $h:=(h_1,\ldots,h_n):\mathbb B_n\to\mathbb C^n$ is a bounded holomorphic mapping. Note that
\begin{equation*}
    h_1^*(z)+\ldots+h_n^*(z)=\gamma(z),\;||z||=1.
\end{equation*}
Consequently, $\gamma$ is a radial function of a bounded holomorphic function $h_1+\ldots+h_n$. Denote the latter by $\gamma$, too. Then we get $h_j^*(z)=\gamma(z)|z_j|^2$, $||z||=1$. We claim that this equality holds for all $z\in\mathbb B_n$. To see the claim fix $j$ and $z\in\mathbb B_n$. Without loss of generality let $j=n$. Consider the function
\begin{equation*}
\psi:\{w^{\prime}=(w_1,\ldots,w_{n-1})\in\mathbb C^{n-1}:|w_1|^2+\ldots+|w_{n-1}|^2<1-|z_n|^2\}\owns w^{\prime}\to h_n(w^{\prime},z_n)\in\mathbb C
\end{equation*}
that is bounded and holomorphic. Note that for almost all $z_n\in\mathbb D$ the radial values satisfy $\psi^*(w^{\prime})=h_n^*(w^{\prime},z_n)=\gamma(w^{\prime},z_n)|z_n|^2$ for $||w^{\prime}||^2:=|w_1|^2+\ldots+|w_{n-1}|^2=1-|z_n|^2$. This however implies that $\psi(w^{\prime},z_n)=h_n(w^{\prime},z_n)|z_n|^2$ for all $w^{\prime}$ with $||w^{\prime}||^2<1-|z_n|^2$, so the case $w^{\prime}=z^{\prime}$ implies the claimed equalities \begin{equation}\label{equation:gamma-module} 
h_j(z)=\gamma(z)|z_j|^2, \; j=1,\ldots,n,\;z\in\mathbb B_n.
\end{equation}
As the functions $h_j$ and $\gamma=h_1+\ldots+h_n$ are holomorphic on $\mathbb B_n$ then differentiating (\ref{equation:gamma-module}) wrt $\overline{z_j}$ we get that $\gamma(z)z_j$ vanishes on $\mathbb B_n$ so $\gamma$ vanishes on $\mathbb B_n$, too.
\end{proof}
    
Consequently,
\begin{equation*}
    M=\{(w,S_{2k+1}(w),\ldots,S_{n}(w)):w\in i(\mathbb B_k)\}.
\end{equation*}
To finish the claim it is sufficient to show that $S_j(w)=0$, $j=2k+1,\ldots,n$, $w\in i(\mathbb B_k)$. To see it denote $G(w):=(S_{2k+1}(w),\ldots,G_{n}(w))$, $w\in i(\mathbb B_k)$ - it is a bounded holomorphic function defined on the ball $i(\mathbb B_k)$. By the fact that $(w,G(w))\in L_n$, $w\cdot w=0$, $w\in i(\mathbb B_k)$ and the Schwarz inequality we get that
\begin{equation*}
    2(||w||^2+||G(w)||^2)<1+|G(w)\cdot G(w)|^2\leq 1+||G(w)||^4,\; w\in i(\mathbb B_k).
\end{equation*}
Then $2||w||^2<(1-||G(w)||^2)^2$, $w\in i(\mathbb B_k)$.
Passing with $w\in i(\mathbb B_k)$ to its boundary we get that $||w||\to 1/\sqrt{2}$ and as $||G(w)||<1$ we get that $||G(w)||\to 0$, so the maximum principle finishes the proof (compare also Remark 2.1 in \cite{Gho-Zwo 2025b}).

We are now left with the situation when the holomorphic retract has the corresponding linear retract being the Lie ball $L_k$, $2\leq k\leq n-1$. We present the proof of the claimed description below.
 
Recall that
\begin{equation*}
    \partial_s L_n=\{\omega x:|\omega|=1,\; x\in\mathbb R^n,\; ||x||=1\}.
\end{equation*}
Moreover, the points from $\partial_s L_n$ (respectively, $\partial_s L_k$) are precisely the non-smooth boundary points of $L_n$ (respectively, $L_k$). As the retraction mapping $i:L_k\to L_n$ is a restriction of linear isomorphism preserving the Minkowski functionals of $L_k$ and $L_n$, $i(L_k)=L_n\cap i(\mathbb C^k)$ we see that $i(z)$ cannot be a smooth boundary point of $L_n$ for any $z\in \partial_s L_k$ so $i(\partial_s L_k)\subset \partial_s L_n$. 

The $\mathbb C$-linear monomorphism $i$ maps the totally real space $\mathbb R^k$ to a $k$-dimensional totally real linear subspace $i(\mathbb R^k)$ of $\mathbb C^n$ that is contained in $\mathbb C\cdot\mathbb R^n$. Choose the real basis $V_1,\ldots,V_k$ of $i(\mathbb R^k)$ such that $V_j\cdot V_l$ is $0$ for $j\neq l$ and $V_j\cdot V_j=\tau_j$, $|\tau_j|=1$, $j=1,\ldots,k$. 

We claim that $\tau_1=\ldots=\tau_k$. 

In fact, choose $u,v$ to be two elements of $i(\mathbb R^k)$ such that $u\cdot v=0$ and $u\cdot u=\tau_1$, $v\cdot v=\tau_2$. To finish the proof of the claim it is sufficient to show that $\tau_1=\tau_2$.  Similarly as in the case of the Euclidean ball we know that the function (norm) $g$ defined by the formula
\begin{equation*}
    g(t,s):=h(tu+sv),\; t,s\in\mathbb R
\end{equation*}
satisfies the parallelogram law. Note that unlike the case of the ball we consider the ball on $\mathbb R^2$ (and not on $\mathbb C^2$). Making use of the calculations carried out in the case of the ball, keeping in mind that $t,s\in\mathbb R$ and the equalities $u\cdot v=0$, $u\cdot u=\tau_1$, $v\cdot v=\tau_2$ we get:
\begin{equation*}
    (t^2-s^2)^2+2t^2s^2\operatorname{Re}(\overline{\tau_1}\tau_2)=\sqrt{P(t,s)},
\end{equation*}
where 
\begin{equation*}
    P(t,s):=(t^2+s^2)^4-2(t^2+s^2)^2|t^2\tau_1+s^2\tau_2|^2+|t^4\tau_1^2+s^4\tau_2^2+2t^2s^2\tau_1\tau_2|^2,\; t,s\in\mathbb R.
    \end{equation*}
Squaring and by comparing the coefficients of polynomials at $t^6s^2$ we get the following:
\begin{equation*}
    4(\operatorname{Re}(\overline{\tau_1}\tau_2)-1)=0,
\end{equation*} which gives $\tau_1=\tau_2$.

 Coming back to to the form of $i(L_k)$ we may assume that $V_j\in\mathbb R^n$, $j=1,\ldots,k$. Transforming further by a map from $SO(n)$ we may additionally assume that $V_j=e_j$, $j=1,\ldots,k$, which shows that we may assume that the linear retract $i(L_k)$ must be equivalent to $L_k\times\{0\}^{n-k}$. Then the general retract corresponding to this linear retract is of the form
\begin{equation*}
    \{(z,f(z)):z\in L_k\}\subset L_n
\end{equation*}
for some holomorphic mapping $f:L_k\to\mathbb C^{n-k}$. Proceeding as in the case $n=3$ (and $k=2$) in \cite{Gho-Zwo 2025b} (Remark 2.1) we conclude that $f\equiv 0$ and this completes the proof of Theorem~\ref{theorem:holomorphic-retracts-lie-ball}.
\end{proof}

\subsection{Proof of Theorem~\ref{theorem:lie-ball-retracts} -- remaining cases}
We complete below the proof of  Theorem~\ref{theorem:lie-ball-retracts} in the remaining cases.

\begin{proof}
At this place we deal with other potential candidates for geometric retracts of the ball $L_n$ that are Cartan domains of rank two. In other words the following instances are possible candidates for holomorphic retracts
 (we also take into consideration well-known holomorphic equivalencies of lower dimensional Cartan domains (like the equivalence of $\mathcal R_{I}(2,2)$ with $L_4$)):
\begin{itemize}
    \item $\mathbb B_k\times\mathbb B_l$, where at least one of $k,l\geq 2$,
    \item $\mathcal R_{I}(m,n)$, $2\leq m\leq n$, $3\leq n$,
    \item $\mathcal R_{II}(5)$ -- skew-symmetric matrices with operator norm less than one of dimension $10$,
    %\item $\mathcal R_{V}(16)$ - one of special Cartan domains of dimension $16$.
    \end{itemize}
    To finish the proof it is sufficient to exclude the cases above.
    
    To achieve it is sufficient to show that the (reducible) Cartan domain $\mathbb D\times\mathbb B_2$ is not a (linear) retract of $L_n$. Actually, if this were the case then as $\mathbb D\times\mathbb B_2$ is a linear retract of $\mathbb B_k\times\mathbb B_l$ with at least one $k,l\geq 2$, the product of two Euclidean balls as in the first case would not be a retract of $L_n$. Note also that the mappings 
    \begin{gather*}
      i:\mathbb D\times\mathbb B_2\owns z\to 
      \begin{bmatrix}
         z_1 & 0 &  0 \\
         0 & z_2 & z_3
         \end{bmatrix}\in \mathcal R_I(2,3),  \\
        r:\mathcal R_I(2,3)\owns A\to (a_{11}, a_{22},a_{23})\in\mathbb D\times \mathbb B_2
    \end{gather*} 
    easily give the retractions of $\mathbb D\times\mathbb B_2$ in $\mathcal R_I(m,n)$ (with $2\leq m\leq n$, $n\geq 3$). Similarly, the mappings
    \begin{gather*}
      i:\mathbb D\times\mathbb B_2\owns z\to 
      \begin{bmatrix}
         0 & z_2 & z_3 & 0 & 0\\
         -z_2 & 0 & 0 &  0 & 0\\
         -z_3  & 0 & 0 & 0 & 0\\
         0 & 0 & 0 & 0 & z_1 \\
         0 & 0 & 0 & -z_1 & 0
         \end{bmatrix}\in \mathcal R_{II}(5),  \\
        r:\mathcal R_{II}(5)\owns A\to (a_{45}, a_{12},a_{13})\in\mathbb D\times \mathbb B_2
    \end{gather*}     
    give the retractions of $\mathbb D\times\mathbb B_2$ is not a retract of $L_n$.
    
    Consequently, to finish the proof we need to show that $\mathbb D\times\mathbb B_2$ is not a retract of $L_n$.
    
Suppose the opposite and let $\mathbb D\times\mathbb B_2$ be a linear retract of $L_n$.
Following the necessary form of retractions of the unit ball $\mathbb B_2$ in $L_n$ (that is established in the ball case in the preceeding subsection) it is of the form
%in Theorem~\ref{theorem:holomorphic-retracts-lie-ball} ) we see that up to an automorphism of $L_n$ linear retract $\mathbb D\times\mathbb B_2$ of $L_n$ would be of the form
\begin{equation*}
    \{i(z)+\lambda u:z\in\mathbb B_2,\lambda\in\mathbb D\},
\end{equation*}
where $i(z):=1/2(z_1,iz_1,z_2,iz_2,0,\ldots,0)$, $z\in\mathbb B_2$
and $u\in \partial L_n$. Consequently, for any $||(z_1,z_2)||=1$ we get
\begin{equation*}
2||i(z)+\lambda u||^2\leq
1+|i(z)+\lambda u)\cdot (i(z)+\lambda u)|^2,\; \lambda\in\mathbb D.
\end{equation*}
Transforming the last inequality we get
\begin{equation*}
    4\operatorname{Re}(i(z)\cdot\overline{\lambda u})+2|\lambda|^2||u||^2-|2\lambda i(z)\cdot u+\lambda^2 u\cdot u|^2\leq 0,\; \lambda\in\mathbb D,\; z\in\partial \mathbb B_2.
\end{equation*}
Taking into consideration the fact that the function on the left side above attains maximum at $\lambda=0$ we get that $i(z)\cdot \overline{u}=0$ for all $z\in\partial\mathbb B_2$. Then
\begin{equation*}
    2||u||^2-|2i(z)\cdot u+\lambda u\cdot u|^2\leq 0,\; \lambda\in\mathbb D,\; z\in\partial\mathbb B_2.
\end{equation*}
The necessary condition in the above inequality is $2||u||^2=4|i(z)\cdot u|^2$. But $||i(z)||^2=1/2$, $z\in\partial\mathbb B_2$ and $i(z)\cdot \overline{u}=0$ so $u$ is proportional to $\overline{i(z)}$ for all $z\in\partial\mathbb B_2$ which implies that $u=0$ 
 -- a contradiction.
\end{proof}

%\begin{remark}
    %This is possible that the special Cartan domain of type (V) cannot be a retract of the Lie ball; however, we are not able to show it yet.
%It is natural to pose the question on a possible description of holomorphic retracts of all Cartan domains.
%\end{remark}

\end{document}